\documentclass[12pt,reqno]{amsart}
\usepackage[T1]{fontenc}
\usepackage{lmodern}
\usepackage[letterpaper,left=.9in,right=.9in,top=.9in,bottom=.72in]{geometry}
\usepackage{amsmath,amssymb,amsthm}
\usepackage[expansion=false]{microtype}
\usepackage{needspace}
\usepackage[hidelinks]{hyperref}

\hypersetup{
  pdftitle={Almost simple groups with identical character degree multisets},
  pdfauthor={Fang Bian and Yong Yang}
}
\newcommand{\Irr}{\operatorname{Irr}}
\newcommand{\Aut}{\operatorname{Aut}}
\newcommand{\Out}{\operatorname{Out}}
\newcommand{\GL}{\operatorname{GL}}
\newcommand{\SL}{\operatorname{SL}}
\newcommand{\PSL}{\operatorname{PSL}}
\newcommand{\PGL}{\operatorname{PGL}}
\newcommand{\cds}{\operatorname{cd}}
\newcommand{\F}{\mathbb F}
\newtheorem{theorem}{Theorem}[section]
\newtheorem{corollary}[theorem]{Corollary}
\newtheorem{lemma}[theorem]{Lemma}
\title[Almost simple groups and character degrees]{Almost simple groups with identical character degree multisets}
\author[F. Bian]{Fang Bian}
\address{Faculty of Mathematics and Statistics, Hubei University, 368 Youyi Avenue, Wuchang District, Wuhan, Hubei 430062, China}
\email{bianfang1998@hotmail.com}
\author[Y. Yang]{Yong Yang}
\address{Department of Mathematics, Texas State University, San Marcos, TX 78666, USA}
\email{yang@txstate.edu}
\date{December 2, 2026}

\begin{document}

\begin{abstract}
For every positive integer $N$, we construct $N$ pairwise nonisomorphic
almost simple groups with a common socle and isomorphic complex group
algebras. For primes $\ell\geq5$ and $p\equiv1\pmod\ell$, the family
contains $(\ell-1)/2$ isomorphism types with socle $\PSL_\ell(p^\ell)$.
This gives a negative answer to Problem 21.59(a) of the
\emph{Kourovka Notebook}.
\end{abstract}

\maketitle

\section{Introduction}

For a finite group $G$, let $\Irr(G)$ denote the set of irreducible
complex characters of $G$. For each positive integer $t$, write
$m_G(t)=|\{\chi\in\Irr(G)\mid\chi(1)=t\}|$.
The Wedderburn decomposition shows that the complex group algebra
$\mathbb C G$ has exactly $m_G(t)$ simple summands isomorphic to
$M_t(\mathbb C)$. Thus two finite groups have isomorphic complex group
algebras if and only if their character degree multisets are equal.

Problem 21.59(a) of the \emph{Kourovka Notebook}
\cite[p.~188]{KN} asks whether an almost simple group is determined,
among all finite groups, by its character degree multiset. Earlier work
of Tong-Viet established such recognition for alternating and sporadic
simple groups, the Tits group, and the finite simple classical groups
of Lie type \cite{TVAS,TVCL}. The recognition theorem was later
completed for all quasisimple groups \cite[Theorem B]{BNOT}.

Our result shows that the simple or quasisimple hypothesis is essential:
it cannot in general be replaced by almost simplicity. We construct
arbitrarily large families of pairwise nonisomorphic almost simple
groups with the same socle and character degree multiset. Recognition
remains valid for $\PSL_n(q)\leq G\leq\PGL_n(q)$ \cite{SI,SIS}; our
extensions have a nontrivial field component and lie outside that
interval. Further background appears in \cite{Vas}.

\begin{theorem}\label{thm:main}
Let $\ell\geq5$ and $p\equiv1\pmod\ell$ be primes. Let $q=p^\ell$,
$S=\PSL_\ell(q)$, and let $\pi\colon\Aut(S)\longrightarrow\Out(S)$
be the natural map. Let $\delta$ generate the diagonal subgroup
$\PGL_\ell(q)/S$, and let $\varphi$ be the image of the entrywise
$p$-power field automorphism. For $a\in\F_\ell^\times$, define
\[
 L_a=\langle\delta^a\varphi\rangle,\qquad G_a=\pi^{-1}(L_a).
\]
Each $G_a$ is almost simple with socle $S$ and $|G_a:S|=\ell$.
All $G_a$ have the same character degree multiset. Moreover,
$G_a\cong G_b$ if and only if $b=\pm a$ in $\F_\ell$.
\end{theorem}

\begin{corollary}\label{cor:unbounded}
For every positive integer $N$, there are a nonabelian simple group $S$
and $N$ pairwise nonisomorphic almost simple groups $G_1,\ldots,G_N$
with socle $S$ such that
$\mathbb C G_1\cong\cdots\cong\mathbb C G_N$ as complex algebras.
\end{corollary}

\Needspace{7\baselineskip}
\begin{proof}
Choose a prime $\ell\geq\max\{5,2N+1\}$ and any prime divisor $p$
of $1+\ell+\cdots+\ell^{\ell-1}$. This sum is $1$ modulo $\ell$,
so $p\ne\ell$. We have $\ell^\ell\equiv1\pmod p$. If
$\ell\equiv1\pmod p$, the sum would be $\ell\not\equiv0\pmod p$.
Since $\ell$ is prime, its multiplicative order modulo $p$ is therefore
$\ell$, and $p\equiv1\pmod\ell$.
Theorem~\ref{thm:main} gives $(\ell-1)/2\geq N$ distinct isomorphism
types, one for each pair $\{a,-a\}$ in $\F_\ell^\times$.
Their equal degree multiplicities give isomorphic complex group algebras.
\end{proof}

For example, $\ell=5$, $p=11$, and $a=1,2$ give two nonisomorphic
groups with socle $\PSL_5(11^5)$ and isomorphic complex group algebras.

The proof rests on an elementary class-splitting calculation and
Clifford theory. The final section discusses the related question
concerning character degree sets.

\section{Proof of the main theorem}

Throughout this section, the notation is as in Theorem~\ref{thm:main},
and $S$ is identified with its inner automorphism group. By
\cite[\S 3.7]{Kas}, $\Aut(S)$ is generated by $\PGL_\ell(q)$,
the field automorphism, and the inverse-transpose automorphism.
We denote the last automorphism and its image in $\Out(S)$ by $\tau$.
The determinant identifies the diagonal quotient with
$\F_q^\times/(\F_q^\times)^\ell$, which has order $\ell$.
The field automorphism raises determinant classes to the $p$th power,
so it fixes them since $p\equiv1\pmod\ell$. The map $\tau$ inverts
them and commutes with the field automorphism. Consequently,
\[
 \Out(S)=(\langle\delta\rangle\times\langle\varphi\rangle)
             \rtimes\langle\tau\rangle,
 \qquad |\delta|=|\varphi|=\ell,\quad |\tau|=2.
\]

It follows that $|G_a:S|=\ell$. Any nontrivial normal subgroup of
$G_a$ contains $S$: its intersection with $S$ is normal in the simple
group $S$, and a trivial intersection would force it to centralize $S$,
whereas $C_{\Aut(S)}(S)=1$. Hence $S$ is the socle of $G_a$.
The subgroups $L_a$ and $L_b$ are conjugate in $\Out(S)$ precisely
when $b=\pm a$. Indeed, $L_a$ has a unique element whose field component
is $\varphi$, and conjugation changes its diagonal exponent only by a sign.

Since $S$ is perfect and $G_a/S$ is abelian,
$S=[S,S]\leq G_a'\leq S$. Thus $G_a'=S$, and every isomorphism
$h\colon G_a\longrightarrow G_b$
restricts to an automorphism $\alpha$ of $S$. Applying $h$ to
$gsg^{-1}$, for $g\in G_a$ and $s\in S$, shows that $h(g)$ acts on $S$
as $\alpha g\alpha^{-1}$. The action on $S$ is faithful, so
$G_b=\alpha G_a\alpha^{-1}$ inside $\Aut(S)$. Conversely, conjugacy
of $L_a$ and $L_b$ gives conjugacy of their full preimages.
This proves the isomorphism assertion of Theorem~\ref{thm:main}.

It remains to compare the degree multiplicities. We first determine
the conjugacy classes moved by $\delta$. The following calculation is
a special case of the class-splitting results in
\cite[\S 3, Theorem 1]{Wall}.

\Needspace{6\baselineskip}
\begin{lemma}\label{lem:classes}
The action of $\langle\delta\rangle$ on the conjugacy classes of $S$
has exactly one orbit of length $\ell$. All other classes are fixed.
\end{lemma}

\begin{proof}
Let $K=\PGL_\ell(q)$. For $x\in S$, the number of $S$-classes in
the $K$-class of $x$ is $[K:S C_K(x)]$. Choose a lift
$X\in\SL_\ell(q)$ of $x$, and regard the natural space $V$ as an
$\F_q[t]$-module on which $t$ acts as $X$.

Suppose that $V=U\oplus W$ is a decomposition into two nonzero such
modules, and let $r=\dim U$. Multiplication by $c\in\F_q^\times$
on $U$ and by $1$ on $W$ centralizes $X$ and has determinant $c^r$.
Since $1\leq r<\ell$, raising to the $r$th power is an automorphism
of the cyclic group $\F_q^\times/(\F_q^\times)^\ell$ of order $\ell$.
These determinant classes therefore exhaust $K/S$, so the $K$-class
of $x$ is a single $S$-class.

Suppose instead that $V$ is indecomposable. The elementary divisor
theorem gives $V\cong\F_q[t]/(h^e)$, where $h$ is irreducible and
$e\deg h=\ell$. If $\deg h=\ell$, then $e=1$, and multiplication
by each $z\in\F_{q^\ell}^\times$ centralizes $X$ and has determinant
$N_{\F_{q^\ell}/\F_q}(z)$. The norm map is onto $\F_q^\times$,
so this case also gives a single $S$-class.

The remaining case has $e=\ell$, and $X$ has one Jordan block with
eigenvalue $\lambda\in\F_q^\times$. Since
$\det X=\lambda^\ell=1$, the scalar $\lambda I$ belongs to
$Z(\SL_\ell(q))$. Hence $x$ is represented by a unipotent matrix
$u=I+N$ with one Jordan block. All such matrices are conjugate in
$\GL_\ell(q)$, so their images form one $K$-class.

A lift $B\in\GL_\ell(q)$ of an element of $C_K(x)$ satisfies
$BuB^{-1}=zu$ for some scalar $z$. Comparing eigenvalues gives $z=1$.
Since $N$ has a cyclic vector, its commuting endomorphisms are exactly
the polynomials in $N$. In a Jordan basis, an invertible polynomial in
$N$ has constant diagonal $c$ and determinant $c^\ell$.
Thus $C_K(x)\leq S$, and this $K$-class splits into exactly $\ell$
$S$-classes. The orbits of $K/S$ are precisely the sets of $S$-classes
contained in a single $K$-class, proving the assertion.
\end{proof}

For an automorphism $\alpha$ of $S$, write $\Irr(S)^\alpha$ for
the irreducible characters fixed by $\alpha$. Inner automorphisms fix
every irreducible character, so this notation also applies to elements
of $\Out(S)$.

\Needspace{7\baselineskip}
\begin{lemma}\label{lem:fixed}
For every $a\in\F_\ell^\times$,
\[
 \Irr(S)^{\delta^a\varphi}
   =\Irr(S)^\delta\cap\Irr(S)^\varphi.
\]
\end{lemma}

\begin{proof}
Let $k(S)$ be the number of conjugacy classes of $S$. By
Lemma~\ref{lem:classes}, $\delta$ fixes $k(S)-\ell$ classes.
On the space of complex class functions, the trace of $\delta$ is
the number of fixed classes when computed in the basis of class
indicators, and the number of fixed irreducible characters when
computed in the irreducible-character basis. Thus precisely $\ell$
irreducible characters are moved by $\delta$. They form a single orbit
$O$, since every nontrivial $\langle\delta\rangle$-orbit has length $\ell$.

Both $\varphi$ and $\tau$ normalize $\langle\delta\rangle$, so both
preserve its unique nontrivial orbit $O$. The restriction of $\delta$
to $O$ is a full $\ell$-cycle. A permutation commuting with a full cycle
is a power of that cycle, so $\varphi$ acts on $O$ as $\delta^j$
for some $j$ modulo $\ell$. Conjugation by $\tau$ fixes $\varphi$
and inverts $\delta$. Restricting to $O$ therefore gives
$\delta^j=\delta^{-j}$. Since $\ell$ is odd, $j=0$.

Consequently, $\varphi$ fixes every member of $O$, whereas
$\delta^a\varphi$ acts on $O$ as a nontrivial power of an $\ell$-cycle.
On the complement of $O$, the action of $\delta^a\varphi$ agrees with
that of $\varphi$, and $\delta$ acts trivially. The equality follows.
\end{proof}

\begin{proof}[Completion of the proof of Theorem~\ref{thm:main}]
For each positive integer $d$, let $c_d=m_S(d)$, and let $f_d$ be the
number of irreducible characters of $S$ of degree $d$ fixed by both
$\delta$ and $\varphi$. Lemma~\ref{lem:fixed} shows that precisely
$f_d$ characters of degree $d$ are $G_a$-invariant for every $a\ne0$.

An invariant character extends to $G_a$ because $G_a/S$ is cyclic
\cite[Corollary 11.22]{Isaacs}. By \cite[Corollary 6.17]{Isaacs},
twisting one extension by the $\ell$ linear characters of $G_a/S$
gives all the irreducible characters above it, each of degree $d$.
The other $c_d-f_d$ characters occur in orbits of length $\ell$.
Each has inertia group $S$ and induces irreducibly to $G_a$, giving
one irreducible character of degree $\ell d$ per orbit
\cite[Theorem 6.11]{Isaacs}. Hence, for every positive integer $t$,
\[
 m_{G_a}(t)=\ell f_t+
 \begin{cases}
 (c_{t/\ell}-f_{t/\ell})/\ell,&\ell\mid t,\\
 0,&\ell\nmid t.
 \end{cases}
\]
This expression includes both possible sources of degree $t$ and is
independent of $a$.
\end{proof}

\section{Character degree sets}

For a finite group $G$, write $\cds(G)=\{t\mid m_G(t)>0\}$.
Problem 20.38 of the \emph{Kourovka Notebook} \cite[p.~163]{KN},
proposed in \cite{SIH}, asks whether $\cds(G)=\cds(H)$, where $G$
is finite and $H$ is almost simple of Lie type, forces $G/A\cong H$
for some abelian normal subgroup $A$ of $G$.

A counterexample with different group orders follows from
\cite[Theorem A]{White}. Let $T=\PSL_2(25)$ and $H=\Aut(T)$.
Write $\delta_0$ and $\varphi_0$ for the diagonal and field generators
of $\Out(T)\cong C_2\times C_2$, respectively, and let $G$ be the
full preimage of $\langle\delta_0\varphi_0\rangle$ in $H$.
In the notation of that theorem, $p=5$, $f=2$, and $d=2$ in both
applications: the base group is $T$ for $G$ and $\PGL_2(25)$ for $H$.
Both groups have nontrivial diagonal projection, so exception~(i)
excludes the degree $13$. The remaining terms give
\[
 \cds(G)=\cds(H)=\{1,25,26,48,52\}.
\]
Since $|T|=25(25^2-1)/2=7800$, we have
$|G|=15\,600<31\,200=|H|$. Thus no quotient of $G$ is isomorphic
to $H$.

Very recently, Wang and Zheng constructed a counterexample to Huppert's
conjecture \cite[Theorem 1.1]{WZ}. For $S=\PSL_4(5)$, let $X$ be the
unique subgroup with $S<X<\PGL_4(5)$ and $[X:S]=2$. They prove
$\cds(X)=\cds(S)$ and $Z(X)=1$, so $X$ is not $S\times A$ for any
nontrivial abelian group $A$. Thus their theorem compares a simple group
with an almost simple extension and proves equality of character degree
sets, exactly the setting of Huppert's conjecture.

Our theorem concerns a stronger invariant but a different comparison.
For every $N$ it gives $N$ pairwise nonisomorphic almost simple groups
with the same socle and the same order whose complete character degree
multiplicities coincide; equivalently, their complex group algebras are
isomorphic. Unlike Wang--Zheng, our groups are all almost simple
extensions rather than a simple group and a proper extension. Thus
neither result contains the other in its precise formulation.

Choosing $a,b\in\F_\ell^\times$ with $b\ne\pm a$ also gives a
counterexample to Problem~20.38 with equal group orders. If
$G_a/A\cong G_b$ for a normal subgroup $A$ of $G_a$, then
$|G_a|=|G_b|$ forces $A=1$, contrary to $G_a\not\cong G_b$.

\section*{Acknowledgements}
OpenAI's ChatGPT was used for mathematical exploration and editorial assistance.
The authors checked the final arguments and are responsible for the contents of the paper.
The second author was supported in part by Simons Foundation Grant \#918096.

\section*{Disclosure Statement}
The authors report no conflict of interest.

\section*{Data Availability Statement}
No data were used in this work.

\begingroup\footnotesize
\setlength{\itemsep}{0pt}
\setlength{\parsep}{0pt}

\endgroup

\begin{thebibliography}{99}

\bibitem{BNOT}
C. Bessenrodt, H. N. Nguyen, J. B. Olsson and H. P. Tong-Viet,
\href{https://doi.org/10.2140/ant.2015.9.601}{Complex group algebras
of the double covers of the symmetric and alternating groups},
\emph{Algebra Number Theory} \textbf{9} (2015), 601--628.

\bibitem{Isaacs}
I. M. Isaacs, \emph{Character Theory of Finite Groups},
Academic Press, New York, 1976.

\bibitem{Kas}
J. Kaspczyk,
\href{https://doi.org/10.1017/fms.2022.53}{A characterization of the groups
$\PSL_n(q)$ and $\operatorname{PSU}_n(q)$ by their $2$-fusion systems,
$q$ odd}, \emph{Forum Math. Sigma} \textbf{10} (2022), e60.

\bibitem{KN}
E. I. Khukhro and V. D. Mazurov (eds.),
\emph{Unsolved Problems in Group Theory. The Kourovka Notebook},
21st ed., Novosibirsk, 2026,
\href{https://kourovkanotebookorg.wordpress.com/wp-content/uploads/2026/11/21tkt-1.pdf}{December update}.

\bibitem{SI}
F. Shirjian and A. Iranmanesh,
\href{https://doi.org/10.1080/00927872.2017.1324868}{Complex group algebras
of almost simple groups with socle $\PSL_n(q)$},
\emph{Comm. Algebra} \textbf{46} (2018), 552--573.

\bibitem{SIH}
F. Shirjian and A. Iranmanesh,
\href{https://doi.org/10.1215/00192082-8165590}{Extending Huppert's
conjecture to almost simple groups of Lie type},
\emph{Illinois J. Math.} \textbf{64} (2020), 49--69.

\bibitem{SIS}
F. Shirjian, A. Iranmanesh and F. Shafiei,
\href{https://doi.org/10.1007/s00009-022-02172-6}{Isomorphism problem
for almost simple linear groups},
\emph{Mediterr. J. Math.} \textbf{19} (2022), article 243.

\bibitem{TVAS}
H. P. Tong-Viet,
\href{https://doi.org/10.1007/s10468-010-9247-1}{Alternating and sporadic
simple groups are determined by their character degrees},
\emph{Algebr. Represent. Theory} \textbf{15} (2012), 379--389.

\bibitem{TVCL}
H. P. Tong-Viet,
\href{https://doi.org/10.1016/j.jalgebra.2012.02.011}{Simple classical
groups of Lie type are determined by their character degrees},
\emph{J. Algebra} \textbf{357} (2012), 61--68.

\bibitem{Vas}
A. V. Vasil'ev,
\href{https://doi.org/10.1007/s10469-026-09851-3}{Arithmetic invariants
for finite simple and related groups},
\emph{Algebra Logic} \textbf{65} (2026), 21--29.

\bibitem{Wall}
G. E. Wall,
\href{https://doi.org/10.1017/S0004972700006675}{Conjugacy classes in
projective and special linear groups},
\emph{Bull. Austral. Math. Soc.} \textbf{22} (1980), 339--364.

\bibitem{WZ}
S. Wang and Z. Zheng, A counterexample to Huppert's conjecture,
Hexagon preprint \href{https://hexagonmath.org/2610.00529v1}{2610.00529v1}
(2026).

\bibitem{White}
D. L. White,
\href{https://doi.org/10.1515/jgt-2012-0026}{Character degrees of
extensions of $\PSL_2(q)$ and $\SL_2(q)$},
\emph{J. Group Theory} \textbf{16} (2013), 1--33.

\end{thebibliography}
\end{document}